\documentclass[11pt,a4paper,reqno]{amsart}
\usepackage[left=27.5mm,right=27.5mm,top=23mm,headheight=17pt,bottom=23mm]{geometry}
\usepackage[T1]{fontenc}
\usepackage{lmodern}
\usepackage[table]{xcolor}
\usepackage{booktabs,etoolbox}
\usepackage[nopatch=eqnum,expansion=false]{microtype}
\definecolor{Navy}{HTML}{173B60}
\definecolor{Teal}{HTML}{00685F}
\definecolor{Blue}{HTML}{205B9A}
\definecolor{Rust}{HTML}{99431E}
\definecolor{Mist}{HTML}{EAF4F2}
\definecolor{Rule}{HTML}{B5C9D4}
\usepackage[colorlinks=true,linkcolor=Blue,citecolor=Teal,urlcolor=Blue,
  linktoc=all]{hyperref}
\hypersetup{pdftitle={Large values of Dirichlet L-functions and their derivatives},
  pdfsubject={Proposed revision of arXiv:2612.07569v1}}
\newcommand{\keybound}[1]{{\color{Rust}#1}}
\newtheoremstyle{mainresult}{8pt plus 2pt minus 2pt}{6pt plus 2pt minus 2pt}
  {\itshape}{}{\bfseries\color{Teal}}{.}{.55em}{}
\newtheoremstyle{supporting}{6pt plus 2pt minus 2pt}{5pt plus 2pt minus 2pt}
  {\itshape}{}{\bfseries\color{Navy}}{.}{.55em}{}
\theoremstyle{mainresult}
\newtheorem{theorem}{Theorem}[section]
\theoremstyle{supporting}
\newtheorem{proposition}[theorem]{Proposition}
\newtheorem{lemma}[theorem]{Lemma}
\makeatletter
\def\@settitle{\begingroup\centering
  \color{Navy}\bfseries\fontsize{18}{21}\selectfont
  \@title\par\vspace{-4pt}
  {\color{Teal}\rule{32mm}{1.3pt}\par}
  \endgroup}
\patchcmd{\@setauthors}{\centering\footnotesize}
  {\centering\small\color{Teal}}{}{}
\patchcmd{\@setauthors}{\MakeUppercase{\authors}}{\scshape\authors}{}{}
\def\section{\@startsection{section}{1}
  \z@{.95\linespacing\@plus.45\linespacing}{.42\linespacing}
  {\normalfont\large\bfseries\color{Navy}\raggedright}}
\def\subsection{\@startsection{subsection}{2}
  \z@{.65\linespacing\@plus.3\linespacing}{-.55em}
  {\normalfont\bfseries\color{Teal}}}
\def\@secnumfont{\bfseries\color{Teal}}
\let\oldtagform@\tagform@
\def\tagform@#1{\oldtagform@{\textcolor{Blue}{#1}}}
\def\paperhead#1{\vbox{\hbox to\textwidth{%
  \normalfont\footnotesize\color{Navy}#1\hfil
  \textcolor{Teal}{\bfseries\thepage}}\vskip4pt
  {\color{Rule}\hrule height.4pt}}}
\def\ps@paper{\ps@empty
  \def\@evenhead{\paperhead{Zikang Dong and Shengbo Zhao}}%
  \def\@oddhead{\paperhead{Large values of Dirichlet $L$-functions and their derivatives}}}
\makeatother
\numberwithin{equation}{section}
\newcommand{\X}{\mathcal X_q^+}
\newcommand{\M}{\mathcal M}
\DeclareMathOperator{\supp}{supp}
\DeclareMathOperator{\realpart}{Re}
\DeclareMathOperator{\imagpart}{Im}
\renewcommand{\Re}{\realpart}
\renewcommand{\Im}{\imagpart}
\newcommand{\norm}[1]{\lVert #1\rVert}
\newcommand{\ip}[2]{\langle #1,#2\rangle}
\title[Large values at and near the central point]{Large values of Dirichlet $L$-functions\\and their derivatives}
\author{Zikang Dong}
\address{(Zikang Dong) School of Mathematical Sciences, Soochow University, Suzhou 215006, P. R. China}
\email{zikangdong@gmail.com}

\author{Shengbo Zhao}
\address{(Shengbo Zhao) School of Mathematical Sciences, Key Laboratory of Intelligent Computing and Applications (Tongji University), Ministry of Education, Tongji University, Shanghai 200092, China}
\email{shengbozhao@hotmail.com}
\hypersetup{pdfauthor={Zikang Dong and Shengbo Zhao}}
\thanks{Proposed revision of \href{https://arxiv.org/abs/2612.07569v1}{arXiv:2612.07569v1}}
\begin{document}
\begin{abstract}
For a fixed integer $\ell\ge0$ we maximize
$(-1)^\ell\Re L^{(\ell)}(s,\chi)$ over Dirichlet characters of prime
conductor $q$ and prescribed parity. At the center, the logarithm of
this maximum is at least $c\sqrt{\log q\,\log_3q/\log_2q}$ for every
fixed $0<c<1$, for even characters at all large primes and for odd
characters outside a power-saving exceptional set. For odd characters
at every large prime we obtain any constant below
$\keybound{\sqrt{\log 2}}$ on the $\sqrt{\log q/\log_2q}$ scale.
At $1/2-A/\log_2q$ with fixed $A>0$, both the modulus and signed
real part gain a factor $q^{A/\log_2q}$ on the corresponding scales.
For odd characters at every large prime, the two lower bounds admit
the same exponential constants when $\keybound{A\ge1/20}$.
These bounds are unconditional. Under GRH for a single primitive
character, we compare its central value with its derivatives through
order $c_0\sqrt{\log q}$.
\end{abstract}
\maketitle
\setcounter{tocdepth}{1}\tableofcontents

\section{Introduction}
\label{sec:intro}
Let $q$ be an odd prime. Write $\mathcal X_q^+$ and $\mathcal X_q^-$ for
the even and odd nonprincipal characters modulo $q$, respectively.
All are primitive. We denote the principal character by $\chi_0$.
We differentiate with respect to $s$ and take $L^{(0)}=L$ and
$(\log n)^0=1$, including at $n=1$.

Write $\log_j$ for the $j$-fold iterated natural logarithm. We use two scales,
\[
 \Phi(q)=\sqrt{\frac{\log q\,\log_3 q}{\log_2 q}},
 \qquad
 \Psi(q)=\sqrt{\frac{\log q}{\log_2 q}}.
\]
De la Bretèche and Tenenbaum \cite[Theorem~1.5]{dBT} proved that, as
$q$ tends to infinity through the primes,
\begin{equation}
 \max_{\chi\in\X}|L(1/2,\chi)|
 \ge \exp\!\left((1-o(1))\Phi(q)\right).
 \label{eq:central}
\end{equation}
Their proof uses large Gál sums to estimate a resonated second moment.
Hough \cite[Theorem~3]{Hough} found large central values in prescribed
angular intervals on the $\Psi(q)$ scale without prescribing parity.
We ask how large a signed real part can be for a given parity and
derivative order, and what a large central value implies for the
derivatives of the same character.

\begin{theorem}\label{thm:signed}
Fix an integer $\ell\ge0$ and $\keybound{0<c<1}$. For every sufficiently large prime $q$,
\begin{equation}
 \max_{\chi\in\X}(-1)^{\ell}\Re L^{(\ell)}(1/2,\chi)
 \gg_{\ell,c}(\log q)^{\ell+1/2}\exp\!\left(c\Phi(q)\right).
 \label{eq:main}
\end{equation}
\end{theorem}
The prescribed sign alternates with the order. Some character has
a large negative real part of the first derivative, and a possibly
different one has a large positive real part of the second derivative.
Taking absolute values gives, for each fixed $\ell\ge0$,
\begin{equation}
 \liminf_{\substack{q\to\infty\\q\ \mathrm{prime}}}
 \frac{\log\max_{\chi\in\X}|L^{(\ell)}(1/2,\chi)|}{\Phi(q)}\ge1 .
 \label{eq:liminf}
\end{equation}
In \eqref{eq:finite}, differentiation gives $\ell$ powers of a logarithm
and the sum over common multiples gives the remaining half power.
Since $\log_2 q=o(\Phi(q))$, a small fixed change in $c$ absorbs any fixed
power of $\log q$. The secondary scale remains open.

Bui and Milinovich \cite{BM} studied nonvanishing of central derivatives
in the even family. Cui, Peng, Song and Zhao \cite{CPSZ} obtained large
derivatives for fixed $1/2<\sigma<1$. Dong et al.\ \cite{DWWZZ} obtained
conditional bounds at the center for quadratic characters of varying
discriminant. Here the conductor is fixed throughout the maximization.
Section~\ref{sec:operator} shows how to control the total error in the
finite Hurwitz expansion at the center.

For odd characters one congruence in the orthogonality relation has
a negative coefficient. Soundararajan \cite[\S7]{SoundICM} explains
the resulting difficulty for Gál sums.
\begin{theorem}\label{thm:odd}
Fix an integer $\ell\ge0$. The following assertions hold unconditionally.
\begin{enumerate}
\item For every $\keybound{0<b<\sqrt{\log 2}}$ and every sufficiently large prime $q$,
\begin{equation}
 \max_{\chi\in\mathcal X_q^-}(-1)^{\ell}\Re L^{(\ell)}(1/2,\chi)
 \gg_{\ell,b}(\log q)^{\ell}\exp\!\left(b\Psi(q)\right).
 \label{eq:odd-uniform}
\end{equation}
\item Fix $0<c<1$ and $\varepsilon>0$. For every sufficiently large $Q$,
all but $O_{\ell,c,\varepsilon}(\keybound{Q^{c^2+\varepsilon}})$ primes $q\in(Q,2Q]$ satisfy
\begin{equation}
 \max_{\chi\in\mathcal X_q^-}(-1)^{\ell}\Re L^{(\ell)}(1/2,\chi)
 \gg_{\ell,c,\varepsilon}(\log q)^{\ell+1/2}\exp(c\Phi(q)).
 \label{eq:odd-density}
\end{equation}
\end{enumerate}
\end{theorem}

For either prescribed parity, Ermoshin \cite[corollary to Theorem~2]{Ermoshin}
obtained a character with
$|L(1/2,\chi)|\ge\exp((1/\sqrt3+o(1))\Psi(q))$ for every sufficiently
large prime. For odd characters, \eqref{eq:odd-uniform} with $\ell=0$
gives a positive real part with any fixed exponential constant below
$\sqrt{\log 2}$. The same range holds for the signed derivative of
each fixed order. The power of $\log q$ in \eqref{eq:odd-uniform} can
be absorbed by an arbitrarily small fixed change of $b$.

The negative congruence costs a factor governed by the product of
the length and the number of nonzero coefficients. A sparse resonator
can therefore extend beyond $\sqrt q$. For the longer resonator we
fix the coefficients throughout $(Q,2Q]$ and count primes at which
the negative contribution is large. Taking $\varepsilon<1-c^2$ in
\eqref{eq:odd-density} makes the exceptional proportion tend to zero.

\subsection*{One character at the center}
We now allow an arbitrary conductor $q$. Write $a=0$ for even characters
and $a=1$ for odd characters. The logarithmic derivative of the gamma
factor at the center is
\begin{equation}
 A_a(q)=\frac12\left(\log\frac q\pi+
          \psi\left(\frac14+\frac a2\right)\right),
 \qquad \psi=\frac{\Gamma'}{\Gamma}.
 \label{eq:A}
\end{equation}
Thus $A_a(q)=\tfrac12\log q+O(1)$ uniformly in the parity. For odd
characters the reflection and duplication formulas give
\[
 A_1(q)=\tfrac12\left(\log(q/\pi)-\gamma-3\log2+\tfrac{\pi}{2}\right).
\]

\newpage
\begin{theorem}\label{thm:pointwise}
Let $\chi$ be primitive and nonprincipal of conductor $q$.
\begin{enumerate}
\item Unconditionally,
\begin{equation}
 \Re\!\left(L'(1/2,\chi)\overline{L(1/2,\chi)}\right)
       =-A_a(q)|L(1/2,\chi)|^2.
 \label{eq:projection}
\end{equation}
Consequently $|L'(1/2,\chi)|\ge|A_a(q)|\,|L(1/2,\chi)|$. For real $\chi$ one has $L'(1/2,\chi)=-A_a(q)L(1/2,\chi)$.
\item There are absolute constants $c_0>0$ and $q_0$ such that if
$q\ge q_0$ and all nontrivial zeros of $L(s,\chi)$ lie on the critical
line, then for every integer $2\le\ell\le c_0\sqrt{\log q}$,
\begin{equation}
 |L^{(\ell)}(1/2,\chi)|\ge
 \keybound{\left(1+\frac{1}{\log q}\right)}A_a(q)^\ell |L(1/2,\chi)|.
 \label{eq:conditional}
\end{equation}
\end{enumerate}
\end{theorem}
Identity \eqref{eq:projection} holds even at a central zero. Otherwise,
multiplying it by $2/|L(1/2,\chi)|^2$ gives the Dirichlet character case
of Murty and Tanabe \cite[(3.11)]{MT}. The gain in \eqref{eq:conditional}
comes from the zeros at order two and persists at higher orders.

For large prime $q$, choose $\chi_q$ attaining the maximum in
\eqref{eq:central}. If GRH holds for $L(s,\chi_q)$, then
\begin{equation}
 \min_{1\le j\le c_0\sqrt{\log q}}
 \frac{|L^{(j)}(1/2,\chi_q)|}{A_0(q)^j}
 \ge
       \max_{\chi\in\X}|L(1/2,\chi)|.
 \label{eq:joint}
\end{equation}
Here one character works for every order in the minimum.

\subsection*{To the left of the critical line}
Return to prime conductors. Fix $A>0$ and put
$\delta=A/\log_2q$ and $s_\pm=\tfrac12\pm\delta$.
For $q$ large enough that $0<\delta<1/4$, the functional equation
for a primitive character of parity $a$ gives
\begin{equation}
 |L(s_-,\chi)|=\left(\frac q\pi\right)^\delta
 \frac{\Gamma((s_++a)/2)}{\Gamma((s_-+a)/2)}
 |L(s_+,\bar\chi)| .
 \label{eq:shift-value}
\end{equation}
The prefactor is $(1+O_A(\delta))q^\delta$. For the signed real part
the phase of the root number also matters. For $A\ge0$ define
\[
 \mathcal J(A)=\int_1^\infty\frac{e^{-2Au}}{u(2u-1)}\,\mathrm du,\qquad
 \beta(A)=1-\frac{1}{\mathcal J(A)}
           \int_1^\infty\frac{e^{-2Au}}{(2u-1)^2}\,\mathrm du .
\]
These quantities govern the exponential gain and the support size, respectively.

\begin{theorem}\label{thm:shift}
Fix $A>0$ and an integer $\ell\ge0$. Let $M_\pm$ be either maximum
below. For each bound fix $b$ in the stated range independently of $q,Q$.
\par\smallskip
{\normalfont\normalsize\centering
\renewcommand{\arraystretch}{1.55}
\setlength{\tabcolsep}{7pt}
\arrayrulecolor{Rule}
\begin{tabular}{>{\raggedright\arraybackslash}m{\dimexpr.40\linewidth-2\tabcolsep\relax}
  >{\centering\arraybackslash}m{\dimexpr.36\linewidth-2\tabcolsep\relax}
  >{\centering\arraybackslash}m{\dimexpr.24\linewidth-2\tabcolsep\relax}}
\toprule
\rowcolor{Mist}
\textcolor{Navy}{\bfseries Maximum $M_\pm$} &
\textcolor{Navy}{\bfseries Part 1} & \textcolor{Navy}{\bfseries Part 2}\\
\midrule
$\displaystyle\max_{\chi\in\mathcal X_q^\pm}|L^{(\ell)}(s_-,\chi)|$ & $0<b<1$ & $0<b<1$\\[2pt]
$\displaystyle\max_{\chi\in\mathcal X_q^\pm}(-1)^\ell\Re L^{(\ell)}(s_-,\chi)$ &
$\keybound{0<b<\min\!\left\{1,\dfrac{1}{2\sqrt{\beta(A)}}\right\}}$ &
$\keybound{0<b<1/\sqrt2}$\\[5pt]
\bottomrule
\end{tabular}\par}
\begin{enumerate}
\item For every sufficiently large prime $q$,
\begin{equation}
 M_-\gg_{A,\ell,b}
 q^\delta(\log q)^\ell\exp\!\left(b\sqrt{\mathcal J(A)}\,\Psi(q)\right).
 \label{eq:shift-uniform}
\end{equation}
In particular, for $\keybound{A\ge1/20}$ both rows allow every fixed $\keybound{0<b<1}$.
\item For every sufficiently large prime $q$,
\begin{equation}
 M_+\gg_{A,\ell,b}
 q^\delta(\log q)^\ell\sqrt{\log_2 q}\,\exp\!\left(b e^{-A}\Phi(q)\right).
 \label{eq:shift-density}
\end{equation}
For every $\varepsilon>0$ and all large $Q$, the same bound holds
for $M_-$ outside $O_{A,\ell,b,\varepsilon}(\keybound{Q^{b^2+\varepsilon}})$
primes in $(Q,2Q]$, with the implied constant allowed to depend on $\varepsilon$.
\end{enumerate}
\end{theorem}
Different characters may attain the two maxima. In
\eqref{eq:shift-density}, taking $\varepsilon<1-b^2$ makes the
proportion of exceptional primes tend to zero.

The function $\beta$ decreases strictly from
$\beta(0)=1-1/(2\log 2)$. The two ranges in part~1 coincide as
soon as $\beta(A)\le1/4$. Section~\ref{sec:threshold} shows that the
unique solution of $\beta(A)=1/4$ lies between
$\keybound{0.04861}$ and $\keybound{0.04862}$.
This threshold concerns the support estimate used in our proof.

For comparison with \href{https://arxiv.org/abs/2612.07569v1}{the first
version}, $u/(2u-1)$ and $e^{-2Au}$ decrease on $[1,\infty)$.
They have nonnegative covariance under the probability measure
$u^{-2}\,\mathrm du$, hence
\[
 \mathcal J(A)\ge(\log 2)\int_1^\infty e^{-2Au}\frac{\mathrm du}{u^2}.
\]
For the modulus and the signed real part, respectively,
\eqref{eq:shift-uniform} gives coefficients of $\Psi(q)$ arbitrarily close to
\[
 \sqrt{\mathcal J(A)}\qquad\text{and}\qquad
 \sqrt{\mathcal J(A)}\min\!\left\{1,\frac{1}{2\sqrt{\beta(A)}}\right\}.
\]
Since $\beta(A)\le\beta(0)$, the squares of both limits are at least
\[
 \frac{\mathcal J(A)\log 2}{4\log 2-2}
 >\frac12\int_1^\infty e^{-2Au}\frac{\mathrm du}{u^2},
\]
where the strict inequality uses $(\log 2)^2/(4\log 2-2)>1/2$.

Dong and Wei \cite[Theorem~1.2]{DW} treat Gál sums as the exponent
approaches $1/2$. For positive quadratic discriminants, Dong et al.\
\cite[Corollary~2]{DWWZZ} obtain the coefficient $e^{-A}$ to the right
of the center under GRH. Lemma~\ref{lem:dBT} constructs one set for
a whole interval of exponents, with bounds on its prime factors
and its $S_{1/3}$ sum. Its primes satisfy
$\log p=(1+o(1))\log_2q$ when the size parameter is a fixed power of $q$,
so each unit change in valuation introduces a factor
$p^{-\delta}=e^{-A+o(1)}$. For the signed real part we use the weight
$1+\Re\epsilon_\chi$, where $\epsilon_\chi$ is the root number.
To control the first two moments of the root number, we keep the
support size below $q^{1/4}$ by a fixed power of $q$. This restricts
$b$ to $b<1/\sqrt2$ in \eqref{eq:shift-density}. In
\eqref{eq:shift-uniform} the support bound improves as $A$ increases,
and the extra restriction disappears once $\beta(A)\le1/4$.

\section{A finite expansion and a quadratic form}
\label{sec:operator}
For $1\le d<q$ define
\[
 w_{\ell}(d)=\left.(-\partial_s)^{\ell}\big[q^{-s}\zeta(s,d/q)\big]\right|_{s=1/2},
\]
where $\zeta(s,x)$ is the Hurwitz zeta function. Throughout this section $q$ is an odd prime and $\ell\ge0$ is fixed.

\begin{lemma}\label{lem:Hurwitz}
For every character $\chi\bmod q$,
\begin{equation}
 (-1)^{\ell} L^{(\ell)}(1/2,\chi)=\sum_{d=1}^{q-1}\chi(d)w_{\ell}(d).
 \label{eq:Hurwitz}
\end{equation}
The coefficients are real and, uniformly for $1\le d<q$,
\begin{equation}
 w_{\ell}(d)=\frac{(\log d)^{\ell}}{\sqrt d}
        +O_{\ell}\!\left(\frac{(\log q)^{\ell}}{\sqrt q}\right).
 \label{eq:kernel}
\end{equation}
\end{lemma}
\begin{proof}
Group the Dirichlet series by residue classes in $\Re s>1$ and continue the resulting finite sum meromorphically \cite[\S25.15(i)]{DLMF}. Differentiation at $s=1/2$ gives \eqref{eq:Hurwitz}, including for $\chi_0$. The recurrence for the Hurwitz zeta function gives
\[
 q^{-s}\zeta(s,d/q)=d^{-s}+q^{-s}\zeta(s,1+d/q).
\]
For $0\le j\le \ell$ the functions $x\mapsto\partial_s^j\zeta(1/2,x)$ are continuous on $[1,2]$ and bounded there. Applying Leibniz's rule to the second term proves \eqref{eq:kernel}.
\end{proof}

Let $G=(\mathbb Z/q\mathbb Z)^\times/\{\pm1\}$ and denote by $[d]$ the class of $d$. On $\ell^2(G)$ use the counting inner product, linear in its first argument. Write
\[
 (U_df)(x)=f([d]^{-1}x),\qquad
 W_{\ell}=\sum_{d=1}^{q-1}w_{\ell}(d)U_d,\qquad
 B_Y=\sum_{\sqrt Y\le d\le Y}\frac{U_d}{\sqrt d}\quad(4\le Y<q).
\]
The characters of $G$ correspond exactly to the even characters modulo $q$. For each of them, $U_d\bar\chi=\chi(d)\bar\chi$. Hence \eqref{eq:Hurwitz} diagonalizes $W_{\ell}$ on an orthogonal basis. Expanding $f\ne0$ in this basis and taking real parts gives
\begin{equation}
 \max_{\substack{\chi\bmod q\\ \chi(-1)=1}}(-1)^{\ell}\Re L^{(\ell)}(1/2,\chi)
 \ge \frac{\Re\ip{W_{\ell} f}{f}}{\norm f_2^2}.
 \label{eq:rayleigh}
\end{equation}

\begin{lemma}\label{lem:test}
If $r$ is a nonzero, nonnegative function on $G$ with $|\supp r|\le N$, then
\begin{align}
 \max_{\substack{\chi\bmod q\\\chi(-1)=1}}(-1)^{\ell}\Re L^{(\ell)}(1/2,\chi)
 &\ge \frac{(\tfrac12\log Y)^{\ell}}{4}\,
      \frac{\norm{B_Yr}_2}{\norm r_2}
   -O_{\ell}\!\left(\frac{N(1+Y)}{\sqrt q}(\log q)^{\ell}\right).
 \label{eq:test}
\end{align}
\end{lemma}
\begin{proof}
For real $f\ge0$, every $\ip{U_df}{f}$ is nonnegative and
\begin{equation}
 \sum_{d=1}^{q-1}\ip{U_df}{f}
 =2\sum_{x\in G}f(x)\sum_{u\in G}f(u^{-1}x)=2\norm f_1^2 .
 \label{eq:sumerrors}
\end{equation}
Use \eqref{eq:kernel}, retaining the coefficient main terms for $\sqrt Y\le d\le Y$. Their logarithmic weights are at least $(\tfrac12\log Y)^{\ell}$. It follows that
\[
 \ip{W_{\ell} f}{f}\ge
 (\tfrac12\log Y)^{\ell}\ip{B_Yf}{f}
 -O_{\ell}\!\left(q^{-1/2}(\log q)^{\ell}\norm f_1^2\right).
\]
Take
\[
 f=\frac r{\norm r_2}+\frac{B_Yr}{\norm{B_Yr}_2}.
\]
The interval in $B_Y$ contains an integer, so $B_Yr\ne0$. We have
$\norm f_2\le2$ and $\norm f_1^2\le (1+Y)N\norm f_2^2$ by the support bound.
The four terms in $\ip{B_Yf}{f}$ are nonnegative. The term pairing
$B_Yr$ with itself contributes $\norm{B_Yr}_2/\norm r_2$.
Substitution into \eqref{eq:rayleigh} proves \eqref{eq:test}.
\end{proof}

\section{Gál sums and even characters}
\label{sec:gal}
For a nonempty finite set $\M$ of positive integers, define
\[
 S_\alpha(\M)=\sum_{m,n\in\M}\left(\frac{(m,n)}{[m,n]}\right)^\alpha .
\]
Here $(m,n)$ and $[m,n]$ denote the greatest common divisor and least common multiple.

We use one form of the prime-block construction of de la Bretèche
and Tenenbaum \cite[\S2]{dBT} for both the central and shifted sums.

\begin{lemma}\label{lem:dBT}
Fix $A\ge0$ and $0<\lambda<2\sqrt2\,e^{-A}$. For every sufficiently
large $N$ there is one set $\M$ with $1\le|\M|\le N$ such that,
simultaneously for $1/2\le\sigma\le1/2+A/\log_2 N$,
\begin{equation}
 S_\sigma(\M)\ge|\M|\exp(\lambda\Phi(N)),\qquad
 S_{1/3}(\M)\le|\M|\exp\!\big(O((\log N)^{4/5})\big).
 \label{eq:dBT}
\end{equation}
Every $m\in\M$ is cube-free, has prime factors at most $(\log N)^{6/5}$
and satisfies $\log m\ll(\log N)^{6/5}$.
\end{lemma}
\begin{proof}
Since $(m,n)/[m,n]\le1$, it suffices to prove the lower bound at
$\sigma=1/2+A/\log_2 N$. Write $L_i=\log_i N$ for $1\le i\le3$.
Fix $u>1$ and $\alpha>0$ with $\alpha\log u<1$.
For $1\le j\le L_2/L_3$ let
\[
 x_j=u^{j+1}L_1L_2,\qquad
 P_j=\#\{p:x_j/u<p\le x_j\},\qquad
 h_j=\left\lfloor\frac{\alpha L_1}{2j^2L_3}\right\rfloor.
\]
Throughout these blocks $\log x_j=L_2+O_u(L_2/L_3)$.
The prime number theorem gives $P_j=(1+o(1))(u-1)u^jL_1$
uniformly, since $u$ is fixed and the smallest endpoint tends to
infinity. Thus $\min_j h_j\to\infty$ and $h_j/P_j=o(1)$ uniformly.

\smallskip
\noindent\textbf{Size of the set.}
In block $j$ assign exponent two to $h_j$ primes, zero to $h_j$ other
primes and one to the rest. Take all products obtained by independent
choices across blocks. Unique factorization and
$\binom nk\le(en/k)^k$ give
\begin{align*}
 \log|\M|&=\sum_j\log\left(\binom{P_j}{h_j}\binom{P_j-h_j}{h_j}\right)
 \le 2\sum_j h_j\log(eP_j/h_j)\\
 &\le\frac{\alpha L_1}{L_3}
 \sum_{j\le L_2/L_3}
 \frac{j\log u+O_{\alpha,u}(1+\log j+\log L_3)}{j^2}
 =(\alpha\log u+o(1))L_1 .
\end{align*}
Here $\sum_{j\le L_2/L_3}1/j=L_3-\log L_3+O(1)$ and
$\sum_{j\ge1}(1+\log j)/j^2$ converges. This proves $|\M|\le N$.
All $x_j$ are at most $L_1^{6/5}$ for large $N$. Thus each member divides
$\prod_{p\le L_1^{6/5}}p^2$, giving the asserted size and prime bounds
by Chebyshev's estimate. For each fixed $m$, at most two values of
$v_p(n)$ have a given positive distance from $v_p(m)$. Hence
\[
 \sum_{n\in\M}\left(\frac{(m,n)}{[m,n]}\right)^{1/3}
 \le\prod_{p\le L_1^{6/5}}\left(1+\frac{2}{p^{1/3}-1}\right)
 \le\exp\!\big(O(L_1^{4/5})\big).
\]
Summing over $m$ gives the upper bound in \eqref{eq:dBT}.

\smallskip
\noindent\textbf{Contribution of each block.}
Fix an element in one block. Among the primes with exponent two,
return $t$ to exponent one, and do the same among those with exponent
zero. Among the primes originally at exponent one, select $t$ new
primes of exponent two and a disjoint set of $t$ of exponent zero.
The resulting elements lie in the block and differ from the fixed
element by one at exactly $4t$ primes. Their total contribution to its row of the Gál sum is at least
\[
 \binom{h_j}{t}^{\!2}\binom{P_j-2h_j}{t}\binom{P_j-2h_j-t}{t}
 x_j^{-4\sigma t}.
\]
Choose $t=\lfloor\sqrt{h_jP_j}\,x_j^{-\sigma}\rfloor$. Uniformly in $j$,
$x_j^{-A/L_2}=e^{-A+o(1)}$ and hence
\[
 \sqrt{h_jP_j}\,x_j^{-\sigma}=(1+o(1))\frac{e^{-A}}{j}
     \sqrt{\frac{\alpha(u-1)}{2u}}\sqrt{\frac{L_1}{L_2L_3}}.
\]
The minimum over $j$ is $\asymp_{A,\alpha,u}\sqrt{L_1 L_3/L_2^3}\to\infty$,
so rounding changes this estimate by a relative $o(1)$. Also
$t/h_j\ll_{\alpha,u} j\sqrt{L_3/(L_1L_2)}=o(1)$, so $2t\le P_j-2h_j$.
For $t=o(n)$, Stirling's formula gives
$\log\binom nt=t\log(en/t)+O(\log(2t)+t^2/n)$.
The logarithm of the displayed block contribution is therefore at least
\[
 4t+4t\log\left(\frac{\sqrt{h_jP_j}\,x_j^{-\sigma}}{t}\right)
 +O\left(\log(2t)+\frac{t^2}{h_j}+\frac{th_j}{P_j}\right)
 =(4+o(1))t.
\]
The error is uniform in $j$. The last error term accounts for replacing
$P_j-2h_j$ and $P_j-2h_j-t$ by $P_j$ in the logarithms.
The kernel factors over the disjoint blocks. Multiplying these lower
bounds in each row and averaging over $m$ gives
\[
 \log\frac{S_\sigma(\M)}{|\M|}
 \ge\left(4e^{-A}\sqrt{\frac{\alpha(u-1)}{2u}}+o(1)\right)\Phi(N).
\]
Take $u$ close enough to one from above and then $\alpha\log u$ close
enough to one from below. The coefficient approaches $2\sqrt2\,e^{-A}$,
so the parameters can be fixed with a strict margin above $\lambda$.
\end{proof}

\begin{proposition}\label{prop:finite}
If every member of $\M$ is coprime to $q$, there is a nonnegative
$r$ on $G$ with $|\supp r|\le|\M|$ and $\norm r_2^2=|\M|$ such that,
for all sufficiently large $Y<q$,
\begin{equation}
 \norm{B_Yr}_2^2\ge
 \frac{\log Y}{5}\left(S_{1/2}(\M)-Y^{-1/24}S_{1/3}(\M)\right).
 \label{eq:truncated}
\end{equation}
\end{proposition}
\begin{proof}
Set $r(x)=\sqrt{\#\{m\in\M:[m]=x\}}$. Fix integers $d,e$ in $[\sqrt Y,Y]$. The number of pairs $(m,n)\in\M^2$ with $dm=en$ and $[dm]=[en]=x$ is at most
\[
 \min\{r([d]^{-1}x)^2,r([e]^{-1}x)^2\}
 \le r([d]^{-1}x)r([e]^{-1}x).
\]
Once one member of such a pair has been specified, the other is determined by the integer equality. Summing over $x$ handles collisions between elements of $\M$ in the same residue class, as in \cite[\S6, (6.7)]{dBT}. Expanding the squared norm, we obtain
\begin{equation}
 \norm{B_Yr}_2^2\ge\sum_{m,n\in\M}
     \sum_{\substack{\sqrt Y\le d,e\le Y\\dm=en}}\frac1{\sqrt{de}}.
 \label{eq:exact}
\end{equation}

Write $m/n=u/v$ in lowest terms. All positive integer solutions of $dm=en$ are $d=tv$, $e=tu$. If $\max(u,v)\le Y^{1/4}$, every integer $t\in[\sqrt Y,Y^{3/4}]$ places $d,e$ in the interval in \eqref{eq:exact}. The resulting weight is
\[
 \frac1{\sqrt{uv}}\sum_{\sqrt Y\le t\le Y^{3/4}}\frac1t
 =\frac1{\sqrt{uv}}\left(\tfrac14\log Y+O(Y^{-1/2})\right).
\]
For large $Y$ this is at least $(\log Y)/(5\sqrt{uv})$.
For each remaining pair $uv>Y^{1/4}$, so
$(uv)^{-1/2}\le Y^{-1/24}(uv)^{-1/3}$. Since $uv=[m,n]/(m,n)$,
removing these pairs from $S_{1/2}(\M)$ costs at most
$Y^{-1/24}S_{1/3}(\M)$. This proves \eqref{eq:truncated}.
\end{proof}

\begin{proof}[Proof of Theorem~\ref{thm:signed}]
Choose $0<\eta<1/2$ and $0<\lambda<2\sqrt2$ such that
\begin{equation}
 \keybound{c<\frac{\lambda}{2}\sqrt{\frac12-\eta}}.
 \label{eq:choice}
\end{equation}
The right side tends to $1$ as $\eta\downarrow0$ and $\lambda\uparrow2\sqrt2$. Set $Y=q^\eta$ and $N=\lfloor\sqrt q/Y\rfloor$. For the set from Lemma~\ref{lem:dBT} with $A=0$, the prime-factor bound ensures $(m,q)=1$ for every $m\in\M$ once $q$ is sufficiently large. Moreover,
\[
 \frac{Y^{-1/24}S_{1/3}(\M)}{|\M|}
 \le \exp\!\left(-\frac{\eta}{24}\log q+O_\lambda((\log N)^{4/5})\right)=o(1).
\]
As $S_{1/2}(\M)\ge |\M|$, Proposition~\ref{prop:finite} now gives
\[
 \frac{\norm{B_Yr}_2}{\norm r_2}\gg
 (\log Y)^{1/2}\sqrt{\frac{S_{1/2}(\M)}{|\M|}}.
\]
By Lemma~\ref{lem:test} and $N(1+Y)\ll\sqrt q$, the maximum over all even characters is at least
\begin{equation}
 c_{\ell}(\log Y)^{\ell+1/2}\sqrt{\frac{S_{1/2}(\M)}{|\M|}}
       -O_{\ell}((\log q)^{\ell})
 \label{eq:finite}
\end{equation}
for some $c_{\ell}>0$. The principal character contributes only $O_{\ell}(1)$, by differentiating $(1-q^{-s})\zeta(s)$ at $s=1/2$. Thus it can be omitted once the displayed lower bound tends to infinity. Finally,
\[
 \frac{\Phi(N)}{\Phi(q)}\longrightarrow\sqrt{\frac12-\eta},
 \qquad \log Y=\eta\log q .
\]
The first inequality in \eqref{eq:dBT} and the strict margin in \eqref{eq:choice} show that the main term of \eqref{eq:finite} dominates both the error and the right side of \eqref{eq:main} up to a constant depending on $\ell,c$.
\end{proof}

\section{The odd-character family}
\label{sec:odd}
\subsection{A bound for every prime modulus}
\label{sec:odduniform}
Write $\mathbb E^-_q$ for the average over the $(q-1)/2$ odd characters modulo the odd prime $q$. For integers $s,t$ prime to $q$,
\begin{equation}
 \mathbb E^-_q\chi(s)\overline{\chi(t)}
 =\mathbf{1}_{s\equiv t\bmod q}-\mathbf{1}_{s\equiv-t\bmod q}.
 \label{eq:oddorthshort}
\end{equation}
We first estimate the second term using both the length of the
resonator and the number of its nonzero coefficients.

\begin{lemma}\label{lem:negative}
Let $\mathcal S\subseteq[1,H]\cap\mathbb N$ have cardinality $K$,
where $1\le H<q/2$. For $n,m\in\mathcal S$, let $a_{n,m}\in[1,q-1]$
be the integer satisfying $a_{n,m}n\equiv-m\pmod q$.
For all nonnegative $f$ supported on $\mathcal S$,
\[
 \sum_{n,m\in\mathcal S}\frac{f_n f_m}{\sqrt{a_{n,m}}}
 \ll \norm f_2^2\sqrt{\frac{KH\log(2H)}q}.
\]
\end{lemma}
\begin{proof}
Write $a_{n,m}n=vq-m$. Then $1\le v\le n$ and $vq-m\ge vq/2$.
For fixed $n,v$ the possible $m$ lie in one residue class modulo $n$.
Consequently
\[
 \sum_{m\in\mathcal S}\frac1{a_{n,m}}
 \le \frac{2n}q\left(1+\frac Hn\right)\sum_{v\le n}\frac1v
 \ll \frac{H\log(2H)}q.
\]
Sum over the $K$ choices of $n$ and apply Cauchy--Schwarz on
$\mathcal S^2$, using $\sum_{n,m\in\mathcal S} f_n^2 f_m^2=\norm f_2^4$.
\end{proof}

\begin{proof}[Proof of Theorem~\ref{thm:odd}, part 1]
For $f$ as in Lemma~\ref{lem:negative}, normalized by $\norm f_2=1$, set
$F(\chi)=\sum_{n\le H}f_n\chi(n)$. As $2H<q$, the mean of $|F|^2$
is $1$ by \eqref{eq:oddorthshort}. Expand the weighted mean
\[
 \mathbb E_q^-\!\left[(-1)^\ell L^{(\ell)}(1/2,\chi)|F(\chi)|^2\right].
\]
For each pair $n,m$ each congruence selects one residue.
The error in \eqref{eq:kernel} thus costs
$O_\ell(q^{-1/2}(\log q)^\ell\norm f_1^2)$,
where $\norm f_1^2\le K$.
Apply Lemma~\ref{lem:negative} to the negative main term and
retain the integer equalities $dn=m$ in the positive main term.
We obtain
\begin{equation}
 \begin{aligned}
 \max_{\chi\in\mathcal X_q^-}(-1)^\ell\Re L^{(\ell)}(1/2,\chi)
 &\ge \sum_{dn\le H}\frac{(\log d)^\ell}{\sqrt d} f_n f_{dn}\\
 &\quad -O_\ell\!\left((\log q)^\ell\sqrt{\frac{KH\log(2H)}{q}}\right),
 \end{aligned}
 \label{eq:shortodd}
\end{equation}
where we used $K^2\le KH$ to absorb the error from \eqref{eq:kernel}.

Fix $0<b<b'<\sqrt{\log 2}$. Choose $b'/\sqrt{\log 2}<\rho<1$
and $0<\xi<1-\rho^2$. Apply Lemma~\ref{lem:meso-short} with
$A=0$ and $b'$ in place of $b$. Then $KH\le q^{\rho^2+\xi}$, so
$2H<q$ for large $q$ and the error in \eqref{eq:shortodd} is $o(1)$.
In \eqref{eq:shortodd} keep only $2\le d\le\sqrt q$. The omitted
$d=1$ term of \eqref{eq:short-resonance} equals $\norm f_2^2=1$.
Since $(\log d)^\ell\ge(\log2)^\ell$ for $d\ge2$, this gives at least
\[
 (\log 2)^\ell\big(\exp(b'\Psi(q))-1\big)-o(1).
\]
Since $\log_2q=o(\Psi(q))$, the margin $b'-b$ absorbs
$(\log q)^\ell$ and proves \eqref{eq:odd-uniform}.
\end{proof}

\subsection{The Gál scale for almost all prime moduli}
\label{sec:odd-density}

For a nonnegative, finitely supported $f$ on positive integers prime
to $q$, define the contribution from the negative congruence by
\begin{equation}
 E_q(f)=\sum_{s,t}f(s)f(t)
       \sum_{\substack{1\le d<q\\q\mid ds+t}}\frac1{\sqrt d}.
 \label{eq:negative-cost}
\end{equation}
The definition imposes no length restriction. In the following counting
argument the coefficients must be fixed before the prime is chosen.

\begin{lemma}\label{lem:exceptional}
Let $Q$ be sufficiently large and let $\mathcal S$ be a set of $K$
positive integers with prime factors less than $Q$ and
$\log s\le C(\log Q)^{6/5}$ for every $s\in\mathcal S$.
Fix $f\ge0$ supported on $\mathcal S$ with $\norm f_2\le2$,
independently of the primes $q\in(Q,2Q]$.
For all but $O_C(K^2(\log Q)^{1/5})$ such primes,
\[
 E_q(f)\le1,\qquad
 \mathbb E_q^-\left|\sum_s f(s)\chi(s)\right|^2=\norm f_2^2.
\]
\end{lemma}
\begin{proof}
Let $\mathcal B$ consist of the primes with $E_q(f)>1$.
Fix $s,t\in\mathcal S$. Each $q\in\mathcal B$ selects a unique
$1\le d_q<q$ with $q\mid d_qs+t$. Since
$\log(ds+t)\ll_C(\log Q)^{6/5}$ for all $s,t\in\mathcal S$ and
$d\le2Q$, the number of prime divisors of $ds+t$ exceeding $Q$ has
a common upper bound $R\ll_C(\log Q)^{1/5}$. Each $d$ thus occurs
at most $R$ times for a fixed pair. In increasing order, with repetitions,
the $i$th entry is at least $i/R$. Hence
\[
 \sum_{q\in\mathcal B}d_q^{-1/2}
 \le\sqrt R\sum_{i\le|\mathcal B|}i^{-1/2}\le 2\sqrt{R|\mathcal B|}.
\]
Multiply by $f(s)f(t)$ and sum over the pairs. Since $\norm f_1^2\le4K$,
\[
 |\mathcal B|\le\sum_{q\in\mathcal B}E_q(f)
 \le8K\sqrt{R|\mathcal B|}.
\]
This gives the stated bound for $|\mathcal B|$.
Discard also primes dividing $s+t$ or a nonzero $s-t$ for any pair
from $\mathcal S$. The same divisor count costs $O_C(K^2(\log Q)^{1/5})$
primes. Equation~\eqref{eq:oddorthshort} gives the claimed identity
for every remaining prime.
\end{proof}

\begin{proof}[Proof of Theorem~\ref{thm:odd}, part 2]
Fix $0<c<1$ and $\varepsilon>0$, and write $Q<q\le2Q$. Choose
$\theta>c^2/2$, $\eta>0$ and $\lambda<2\sqrt2$ so that
\begin{equation}
 \theta+\eta<\min\{\tfrac12,c^2/2+\varepsilon/2\},
 \qquad \keybound{\tfrac12\lambda\sqrt{\theta}>c} .
 \label{eq:odd-density-parameters}
\end{equation}
Set $N=\lfloor Q^\theta\rfloor$ and $Y=Q^\eta$.
Choose $\M$ by Lemma~\ref{lem:dBT} with $A=0$.
Use the same weights for every prime in the interval.
On the positive integers with counting measure, take $r=\mathbf1_\M$ and
\[
 (Bv)(n)=\sum_{\substack{\sqrt Y\le d\le Y\\d\mid n}}\frac{v(n/d)}{\sqrt d},
 \qquad f=\frac r{\norm r_2}+\frac{Br}{\norm{Br}_2}.
\]
Here $\norm r_2^2=|\M|$. On the integers, expanding $\norm{Br}_2^2$
gives exactly the sum on the right of \eqref{eq:exact}. The count of
integer solutions following that equation, together with \eqref{eq:dBT}, gives
\[
 \frac{\norm{Br}_2}{\norm r_2}
 \gg (\log Y)^{1/2}\exp\!\left(\frac{\lambda}{2}\Phi(N)\right).
\]
Indeed $Y^{-1/24}S_{1/3}(\M)/|\M|=o(1)$ by Lemma~\ref{lem:dBT}.
Put $\mathcal S=\supp f$ and $K=|\mathcal S|\le N(1+Y)$. Then
$0\le f$, $1\le\norm f_2\le2$ and $\norm f_1^2\le4K$. Each $s\in\mathcal S$
has $\log s\ll_\lambda(\log Q)^{6/5}$, and all its prime factors are less than $Q$.

Put $F(\chi)=\sum_{s\in\mathcal S}f(s)\chi(s)$. By \eqref{eq:oddorthshort},
each pair $s,t$ selects one residue for each sign in $ds\equiv\pm t\bmod q$.
Retain only the equalities $ds=t$ with $\sqrt Y\le d\le Y$ in the
positive main term. Bound the negative term using
$(\log d)^\ell\le(\log q)^\ell$. By \eqref{eq:kernel} we get
\begin{equation}
 \begin{aligned}
 &\Re\,\mathbb E^-_q\!\left[(-1)^\ell L^{(\ell)}(1/2,\chi)|F(\chi)|^2\right]\\
 &\qquad\ge(\tfrac12\log Y)^\ell\langle Bf,f\rangle
     -(\log q)^\ell E_q(f)-O_\ell(KQ^{-1/2}(\log Q)^\ell).
 \end{aligned}
 \label{eq:odd-density-moment}
\end{equation}
The four terms in $\langle Bf,f\rangle$ are nonnegative, and one of them is
$\norm{Br}_2/\norm r_2$.

Lemma~\ref{lem:exceptional} gives $E_q(f)\le1$ and
$\mathbb E^-_q|F(\chi)|^2=\norm f_2^2$ outside
$O_{c,\varepsilon}(K^2(\log Q)^{1/5})$ primes. By
\eqref{eq:odd-density-parameters},
$K^2(\log Q)^{1/5}\ll Q^{c^2+\varepsilon}$ and $K/\sqrt Q=o(1)$.
Both errors in \eqref{eq:odd-density-moment} are then $O_\ell((\log Q)^\ell)$.
Since $\log Y=\eta\log Q$, the positive term dominates. Dividing
by $\norm f_2^2\le4$ gives a lower bound of order
\[
 (\log Y)^{\ell+1/2}\exp\!\left(\frac{\lambda}{2}\Phi(N)\right).
\]
Finally $\Phi(N)/\Phi(q)=\sqrt\theta+o(1)$ uniformly for $Q<q\le2Q$,
and $\log Y\asymp_\eta\log q$. The strict margin in
\eqref{eq:odd-density-parameters} proves the asserted bound.
\end{proof}

\section{Resonance to the left of the critical line}
\label{sec:left}
\subsection{A sparse resonator}
We use this construction both at the center and at $s_+$.
Lemma~\ref{lem:negative} makes the product $HK$ of length and support
size relevant. Requiring at least $j$ distinct prime factors in the
range below gives $K\le H\exp(O(j))/j!$. When $j\asymp\log q/\log_2 q$,
this bounds $\log(HK)$ by $2\log H-(1+o(1))j\log_2 q$,
suggesting the weight $2\log p-\log_2 q$.
\begin{lemma}\label{lem:meso-short}
Fix $A\ge0$, $0<\rho<1$, $0<b<\rho\sqrt{\mathcal J(A)}$ and $\xi>0$.
Write $\sigma=1/2+A/\log_2 q$.
For every sufficiently large $q$ there is a nonnegative vector $f$
with $\norm f_2=1$ supported on $K$ integers in $[1,H]$ such that
$\keybound{HK\le q^{\rho^2+\xi}}$, $\keybound{K\le q^{\beta(A)\rho^2+\xi}}$ and
\begin{equation}
 \sum_{\substack{dm\le H\\d\le\sqrt q}}
       \frac{f_m f_{dm}}{d^\sigma}\ge\exp(b\Psi(q)).
 \label{eq:short-resonance}
\end{equation}
\end{lemma}
\begin{proof}
We adapt the squarefree multiplicative coefficients of
Soundararajan \cite[Theorem~2.1]{Sound}.
Write $T=\log q$, $t=\log T$ and choose a fixed $B>1$ so large that
\[
 J_B=\int_1^B \frac{e^{-2Au}}{u(2u-1)}\,\mathrm du
 \quad\text{satisfies}\quad b<\rho\sqrt{J_B}.
\]
In this proof all prime sums and products are over $Tt\le p\le T^B$. Put
\[
 w_p=2\log p-t,\qquad I=\sum_p\frac{p^{-2\sigma}}{w_p},
 \qquad L=\rho\sqrt{T/I},\qquad r(p)=\frac{Lp^{-\sigma}}{w_p}.
\]
Extend $r$ multiplicatively to squarefree products of these primes,
with $r(1)=1$, and set it to zero elsewhere. Mertens' estimate gives
\[
 \sum_{Tt\le p\le T^v}\frac1p=\log v+O_B\left(\frac{\log t}{t}\right)
 \qquad(1\le v\le B).
\]
Indeed $\log(Tt)=t+\log t$, and if the range is empty because
$T^v<Tt$, then $\log v\le(\log t)/t$. For any fixed continuously
differentiable $g$ on $[1,B]$, partial summation with $e^{-2Au}g(u)$ gives
\[
 \sum_p p^{-2\sigma}g(\log p/t)
 =\int_1^B e^{-2Au}g(u)\frac{\mathrm du}{u}
   +O_{A,B,g}\left(\frac{\log t}{t}\right).
\]
In particular $I\sim J_B/t$, $L\asymp_{A,B,\rho}\sqrt{Tt}$,
and $\max_p r(p)\ll_{A,B}1/t$ since $p\ge Tt$.

Put $W_p=1+r(p)^2+r(p)p^{-\sigma}$. Before truncation the two sums are
\[
 U=\sum_{d,m}\frac{r(m)r(dm)}{d^\sigma}=\prod_p W_p,
 \qquad V=\sum_n r(n)^2=\prod_p(1+r(p)^2).
\]
Since $r(p)^2+r(p)p^{-\sigma}\ll_{A,B}t^{-2}$, expanding the logarithm gives
\[
 \log\frac UV
 =\sum_p\log\left(1+\frac{r(p)p^{-\sigma}}{1+r(p)^2}\right)
 =(1+o(1))LI=(\rho\sqrt{J_B}+o(1))\Psi(q).
\]

Divide the summands of $U$ by $U$ to obtain a probability measure
on $(d,m)$. The choices at distinct primes are independent.
At $p$ the events $p\mid m$ and $p\mid d$ are disjoint, with
respective probabilities $r(p)^2/W_p$ and $r(p)p^{-\sigma}/W_p$.
Let $\omega(m)$ count the distinct prime factors of $m$ and put
\[
 \alpha=\frac{\rho^2}{J_B}\int_1^B\frac{e^{-2Au}}{(2u-1)^2}\,\mathrm du,
 \qquad
 \kappa=\frac{\rho^2}{J_B}\int_1^B\frac{e^{-2Au}}{u(2u-1)^2}\,\mathrm du.
\]
Here $0<\kappa<\alpha$ and $2\alpha-\kappa=\rho^2$.
Since $\log p/w_p\le1$ and $\sum_p p^{-2\sigma}=O_B(1)$,
\[
 \mathbb E\log d\le L\sum_p\frac{p^{-2\sigma}\log p}{w_p}
                 \ll_B L=o(T).
\]
Using $W_p=1+o(1)$ uniformly and the preceding partial summation, we get
\begin{align*}
 \mathbb E\log(dm)&=(1+o(1))L^2\sum_p\frac{p^{-2\sigma}\log p}{w_p^2}
                       +o(T)=(\alpha+o(1))T,\\
 \mathbb E\omega(m)&=(1+o(1))L^2\sum_p\frac{p^{-2\sigma}}{w_p^2}
                       =(\kappa+o(1))T/t .
\end{align*}
Independence and $\log p\le Bt$ imply
$\operatorname{Var}(\log(dm))\le Bt\,\mathbb E\log(dm)\ll_B Tt$
and $\operatorname{Var}(\omega(m))\le\mathbb E\omega(m)\ll T/t$.

Choose $0<\eta<\min\{\kappa,\xi/4\}$, and put
\[
 H=\lfloor q^{\alpha+\eta}\rfloor,\qquad
 j=\lceil(\kappa-\eta)T/t\rceil,\qquad
 \mathcal S=\{n\le H:r(n)>0,\ \omega(n)\ge j\}.
\]
For large $q$ the gaps from the respective means to the cutoffs for
$\log(dm)$ and $\omega(m)$ are at least $\eta T/2$ and $\eta T/(2t)$.
Chebyshev's inequality gives a combined failure probability
$O_{\eta,B}(t/T)$. Markov's inequality bounds the probability of
$d>\sqrt q$ by $O_B(L/T)$. Hence
\[
 \Pr\{dm\le H,\ \omega(m)\ge j,\ d\le\sqrt q\}=1-o(1).
\]
On this event both $m$ and $dm$ belong to $\mathcal S$. Counting the
multiples of products of $j$ distinct primes in this range gives
\[
 K=|\mathcal S|\le \frac{H}{j!}\left(\sum_p\frac1p\right)^j
      \le q^{\alpha-\kappa+2\eta+o(1)} .
\]
Indeed $\sum_p1/p=O_B(1)$ and $\log(j!)=(\kappa-\eta+o(1))T$.
It follows that $HK\le q^{\rho^2+3\eta+o(1)}$.

For the separate bound on $K$, use $2\alpha-\kappa=\rho^2$ to write
\[
 \frac{\alpha-\kappa}{\rho^2}
 =1-\frac{\alpha}{\rho^2}
 =\frac{1}{J_B}\int_1^B
    \frac{u-1}{2u-1}\frac{e^{-2Au}}{u(2u-1)}\,\mathrm du
 \le\beta(A).
\]
Indeed the integral divided by $J_B$ is a weighted average of the
increasing function $(u-1)/(2u-1)$. Extending the upper limit to
infinity in both the integral and its normalizing factor increases
this average to $\beta(A)$. As $3\eta<\xi$, both support bounds follow.
Finally take $f=r\mathbf1_{\mathcal S}/\norm{r\mathbf1_{\mathcal S}}_2$.
The numerator retained in \eqref{eq:short-resonance} before normalization
is at least $(1-o(1))U$ and the squared norm is at most $V$.
The strict inequality $b<\rho\sqrt{J_B}$ proves the claim.
\end{proof}

\subsection{A reflected kernel and a common test function}
\label{sec:reflected-kernel}
Fix $A>0$ and use $s_\pm=1/2\pm\delta$ with $\delta=A/\log_2q$.
Throughout the rest of this section take $q$ so large that
$\delta+1/\log q<1/4$. Thus all circles used below stay inside
$1/4<\Re s<3/4$ in the $s$-plane. For a primitive character of
parity $a$ with root number $\epsilon_\chi$, set
\[
 Y_\chi=q^{-\delta}(-1)^{\ell}L^{(\ell)}(s_-,\chi),\qquad
 X_\chi=\overline{\epsilon_\chi}\,Y_\chi,\qquad \ell\ge0 .
\]
These two quantities have the same modulus. We first estimate the real part of $X_\chi$.
With
\[
 J(z)=\pi^{-\delta+z}
       \frac{\Gamma((s_+-z+a)/2)}{\Gamma((s_-+z+a)/2)},
\]
the functional equation gives
\begin{equation}
 q^{-\delta}\overline{\epsilon_\chi}L(s_-+z,\chi)
       =q^{-z}J(z)L(s_+-z,\bar\chi).
 \label{eq:reflected-fe}
\end{equation}
Here $J(0)=1+O_A(\delta)$ and its derivatives of any fixed order at zero are uniformly bounded as $q\to\infty$, for both parities. Differentiating the finite Hurwitz expansion on the right gives
\begin{align}
 X_\chi&=\sum_{n=1}^{q-1}\bar\chi(n)K_{q,\ell}(n),\notag\\
 K_{q,\ell}(n)&=n^{-s_+}P_{q,\ell}(\log(q/n))+O_{\ell,A}(q^{-s_+}),
 \qquad P_{q,\ell}(t)=\left.(-\partial_z)^{\ell}[J(z)e^{-tz}]\right|_{z=0}.
 \label{eq:left-dual-kernel}
\end{align}
In the Hurwitz remainder the powers of $q$ cancel exactly before
differentiation, since $q^{-z}q^{-(s_+-z)}=q^{-s_+}$. The remaining
factor $J(z)\zeta(s_+-z,1+n/q)$ has bounded derivatives of fixed
order at zero by compactness. The polynomial $P_{q,\ell}$ is real,
has leading coefficient $J(0)\ge1/2$ for large $q$, and has bounded
lower coefficients. It is therefore at least $t^\ell/4$ above a
fixed positive threshold. Below that threshold $t=\log(q/n)$ implies
$n\gg_{\ell,A}q$. For $n\le Z\le\sqrt q$ we have $t\ge\tfrac12\log q$.
Combining the ranges, for $4\le Z\le\sqrt q$ we get
\begin{align}
 K_{q,\ell}(n)&\ge c_{\ell}(\log q)^{\ell} n^{-s_+}\mathbf 1_{n\le Z}-C_{\ell,A}q^{-s_+},\notag\\
 |K_{q,\ell}(n)|&\ll_{\ell,A}(\log q)^{\ell} n^{-1/2}.
 \label{eq:left-positive}
\end{align}
The direct expansion for $Y_\chi$ has coefficients
\begin{equation}
 q^{-\delta}(\log n)^{\ell} n^{-s_-}
       +O_{\ell,A}\big(q^{-1/2}(\log q)^{\ell}\big).
 \label{eq:left-direct-kernel}
\end{equation}
Its main term lies in $[0,(\log q)^{\ell}n^{-1/2}]$, with $(\log n)^0=1$. These inequalities are uniform when $q$ lies in a dyadic interval.

Write $\mathbb E_{q,a}^*$ for $2/(q-1)$ times the sum over primitive
characters of the given parity. Its total mass is $1$ for odd
characters and $1-2/(q-1)$ for even characters. Use nonnegative
coefficients $f$ with finite support of size $K$. For even characters
take $f$ on the group
$G$ from Section~\ref{sec:operator} and put $F(\chi)=\sum_{x\in G}f(x)\chi(x)$.
For odd characters take $f$ on positive integers coprime to $q$ and
put $F(\chi)=\sum_m f(m)\chi(m)$. Use $E_q(f)$ as defined in
\eqref{eq:negative-cost} for odd characters and set $E_q(f)=0$
for even characters. For $Q<q\le2Q$ take
$\sigma_*=1/2+A/\log_2 Q\ge s_+$, and let
\[
 Bf=\sum_{d\le Z}d^{-\sigma_*}U_df .
\]
Here $U_d$ is the group translation in the even case and $U_df(n)=\mathbf1_{d\mid n}f(n/d)$ in the odd case. For an individual prime we may use $\sigma_*=s_+$. Then
\begin{align}
 \Re\mathbb E_{q,a}^*[X_\chi|F|^2]
 &\ge c_\ell(\log q)^\ell\langle Bf,f\rangle-\mathcal D_q(f),\notag\\
 \Re\mathbb E_{q,a}^*[Y_\chi|F|^2]&\ge-\mathcal D_q(f),\qquad
 \mathcal D_q(f)=C_{\ell,A}(\log q)^\ell
 \left(q^{-1/2}\norm f_1^2+E_q(f)\right).
 \label{eq:left-two-averages}
\end{align}
For odd characters, expand $|F|^2$ and interchange the two indices
when needed, using $|F(\chi)|=|F(\bar\chi)|$. By \eqref{eq:oddorthshort},
a coefficient at $d$ is paired with
\[
 \sum_{m,n}f(m)f(n)
  \big(\mathbf1_{dm\equiv n\bmod q}-\mathbf1_{dm\equiv -n\bmod q}\big).
\]
In the positive congruence retain $dm=n$ with $d\le Z$ for the
positive main term of \eqref{eq:left-positive}, using $d^{-s_+}\ge
d^{-\sigma_*}$. Its negative congruence costs at most
$O_{A,\ell}((\log q)^\ell E_q(f))$ by the absolute bound.
For \eqref{eq:left-direct-kernel} discard the positive main term and
use the same bound for the negative congruence. Each sign selects
one residue per pair, so the remainders cost at most
$O_{A,\ell}(q^{-1/2}(\log q)^\ell\norm f_1^2)$.

For even characters, first sum over the full parity class. The
coefficient at $d$ is paired with $\langle U_df,f\rangle\ge0$ on $G$.
For this step only, define the principal contribution to $X_\chi$ by
differentiating the right side of \eqref{eq:reflected-fe} at $\chi_0$.
This does not use a primitive functional equation for $\chi_0$.
That value and the direct principal term for $Y_\chi$ are
$O_{\ell,A}((\log q)^\ell)$ by $L(s,\chi_0)=(1-q^{-s})\zeta(s)$.
Removing them costs $O_{\ell,A}(q^{-1}(\log q)^\ell\norm f_1^2)$.
Each pair selects at most two residues, so the preceding remainder
estimate applies. In either parity $\norm f_1^2\le K\norm f_2^2$.

For the long resonator take $0<\theta<1$ and set
\[
 N=\lfloor Q^\theta\rfloor,\qquad Z=\exp((\log Q)^{9/10}).
\]
For large $Q$, $Z\le\sqrt Q$ and
$s_+\le\sigma_*\le 1/2+A/\log_2N$ because $N\le Q<q$.
Choose $\M$ once by Lemma~\ref{lem:dBT} for fixed
$0<\lambda<2\sqrt2\,e^{-A}$. All prime factors of its elements
are less than $Q$. For even characters take
$r(x)=\sqrt{\#\{m\in\M:[m]=x\}}$ and for odd characters take
$r=\mathbf1_\M$ on the positive integers. In both cases put
\[
 f=\frac r{\norm r_2}+\frac{Br}{\norm{Br}_2}.
\]
Then $K\le |\M|(1+Z)$, $\norm r_2^2=|\M|$, $1\le\norm f_2\le2$ and
$\langle Bf,f\rangle\ge\norm{Br}_2/\sqrt{|\M|}$.
As in Proposition~\ref{prop:finite}, write $m/n=u/v$ in lowest terms.
If $\max(u,v)\le\sqrt Z$, the solutions $d=tv$, $e=tu$ with $t\le\sqrt Z$ give
\begin{equation}
 \norm{Br}_2^2
 \ge\left(\sum_{t\le\sqrt Z}t^{-2\sigma_*}\right)
    \left(S_{\sigma_*}(\M)-Z^{-1/12}S_{1/3}(\M)\right).
 \label{eq:left-gal-test}
\end{equation}
On the integers retain the terms with $dm=en$. For even characters
use the same matching argument as in Proposition~\ref{prop:finite}.
The discarded pairs satisfy $uv>\sqrt Z$, so
$(uv)^{-\sigma_*}\le Z^{-1/12}(uv)^{-1/3}$.
By integral comparison,
\[
 \sum_{t\le\sqrt Z}t^{-2\sigma_*}
 =\frac{1-\exp(-A\log Z/\log_2 Q)}{2A/\log_2 Q}+O(1)
 \sim\frac{\log_2 Q}{2A}.
\]
By \eqref{eq:dBT}, $Z^{-1/12}S_{1/3}(\M)/|\M|$ is at most
$\exp(-(\log Q)^{9/10}/12+O((\log Q)^{4/5}))=o(1)$.
Taking square roots in \eqref{eq:left-gal-test} yields
\[
 \langle Bf,f\rangle\gg_A
 \sqrt{\log_2 Q}\sqrt{\frac{S_{\sigma_*}(\M)}{|\M|}}.
\]

\subsection{Recovering the real projection on the left}
\label{sec:root-filter}
For an even test choose one positive representative of each quotient class in the support. Put
\[
 D_F=\mathbb E_{q,a}^*|F|^2,\qquad T=\Re\,\mathbb E_{q,a}^*[X_\chi|F|^2].
\]
\begin{lemma}\label{lem:root-filter}
Fix $\ell\ge0$ and suppose $D_F>0$.
There is a constant $C_{A,\ell}>0$ such that, whenever
\[
 \Delta=C_{A,\ell}(\log q)^\ell
       \big(E_q(f)+q^{-1/4}\norm f_1^2\big)<T/2,
\]
we have
\begin{equation}
 q^{-\delta}\max_{\substack{\chi\bmod q,\ \chi\ne\chi_0\\
                  \chi(-1)=(-1)^a}} (-1)^{\ell}\Re L^{(\ell)}(s_-,\chi)
 \ge \frac{T-2\Delta}{4D_F}.
 \label{eq:root-filter}
\end{equation}
In particular, if $\norm f_1^2/D_F\ll q^h$ for some fixed $h<1/4$,
the contribution of the root numbers to $\Delta/D_F$ is $o(1)$.
\end{lemma}

\begin{proof}
Write $\tau(\chi)=\sum_{x=1}^{q-1}\chi(x)e^{2\pi ix/q}$ and
$\epsilon_\chi=\tau(\chi)/(i^a\sqrt q)$. The nonnegative weight
$(1+\Re\epsilon_\chi)|F(\chi)|^2$ has mean at most $2D_F$.
Its normalized numerator is
\begin{equation}
 \Re\,\mathbb E_{q,a}^*\!\left[
    \left(\epsilon_\chi X_\chi+\tfrac12 X_\chi+
              \tfrac12\epsilon_\chi^2X_\chi\right)|F(\chi)|^2\right].
 \label{eq:root-decomp}
\end{equation}
The first term is $\Re\,\mathbb E_{q,a}^*[Y_\chi|F|^2]\ge-\mathcal D_q(f)$
by \eqref{eq:left-two-averages}. The middle term equals $T/2$.
For $j=1,2$ and $q\not\mid t$ one has
\begin{equation}
 \left|\mathbb E_{q,a}^*[\epsilon_\chi^j\chi(t)]\right|\ll q^{-1/2}.
 \label{eq:root-Weil}
\end{equation}
Indeed, expand the Gauss sums and apply orthogonality with the two
congruences $tx_1\cdots x_j\equiv\pm1\pmod q$. For $j=1$ these give
two additive phases. For $j=2$ each contribution, before division by
$q$, is a classical Kloosterman sum
$\sum_{x\bmod q}^{*} e^{2\pi i(x\pm t^{-1}x^{-1})/q}$, bounded by
$2\sqrt q$ by Weil's bound \cite[Ch.~11]{IK}. To use full parity orthogonality,
we may extend the Gauss sum formula for $\epsilon_\chi$ to $\chi_0$.
Since $\tau(\chi_0)=-1$, removing the principal term costs $O(q^{-1-j/2})$.

To estimate the last term of \eqref{eq:root-decomp} we need a shorter
expansion. For primitive $\chi$ put
\[
 \Theta_\chi(y)=\sum_{n\ge1}\chi(n)n^a e^{-\pi n^2y/q},\qquad
 \Theta_\chi(y)=\epsilon_\chi y^{-1/2-a}\Theta_{\bar\chi}(1/y).
\]
The second equality follows by Poisson summation in residue classes
modulo $q$. In the odd case the Fourier transform of
$x e^{-\pi y x^2/q}$ contributes the factor $1/i$ in $\epsilon_\chi$.
For $\Re s>1$ termwise integration gives
\[
 \int_0^\infty\Theta_\chi(y)y^{(s+a)/2}\frac{\mathrm dy}{y}
 =\left(\frac q\pi\right)^{(s+a)/2}
   \Gamma\left(\frac{s+a}{2}\right)L(s,\chi).
\]
The transformation law gives exponential decay at zero and hence
continuation of the integral to every $s$. Define
\[
 V_a(s,x)=\frac{\Gamma((s+a)/2,x)}{\Gamma((s+a)/2)},\qquad
 Q_a(s)=\left(\frac q\pi\right)^{1/2-s}
           \frac{\Gamma((1-s+a)/2)}{\Gamma((s+a)/2)}.
\]
Split at $y=1$ and substitute $1/y$ in the lower part.
After division by the completed gamma factor, for $s$ near $s_-$ we obtain
\begin{align*}
 L(s,\chi)={}&\sum_{d\ge1}\chi(d)d^{-s}V_a(s,\pi d^2/q)\\
 &+\epsilon_\chi Q_a(s)\sum_{d\ge1}\bar\chi(d)d^{s-1}
                         V_a(1-s,\pi d^2/q).
\end{align*}
On $|s-s_-|=1/\log q$, both $V$-factors are $O(e^{-x/2})$ at $x=\pi d^2/q$
and $Q_a(s)\ll_A q^\delta$. The first bound follows directly from
the integral for the incomplete gamma function, since both shape
parameters stay in a fixed compact subset of the right half-plane.
After multiplication by $q^{-\delta}$, the sums of the absolute
coefficients of the two series on this circle are therefore
$O_A(q^{1/4-\delta/2})$. Indeed, the first is
$\ll q^{-\delta}q^{(1-\Re s)/2}$ and the second
$\ll q^{\Re s/2}$. The same bounds hold with the supremum on this
circle taken separately for each coefficient, by replacing $\Re s$
by the appropriate endpoint $s_-\pm1/\log q$.
Cauchy's formula thus bounds the total absolute mass of their
normalized $\ell$th-derivative coefficients by
$O_{A,\ell}(q^{1/4-\delta/2}(\log q)^{\ell})$.
Now $\epsilon_\chi^2 X_\chi=q^{-\delta}\epsilon_\chi(-1)^{\ell}L^{(\ell)}(s_-,\chi)$,
so the two series carry the root powers $1$ and $2$, respectively.
Terms with $q\mid d$ vanish. All remaining character arguments after
expansion of $|F|^2$ are units modulo $q$. Applying
\eqref{eq:root-Weil} coefficient by coefficient gives
\[
 \left|\mathbb E_{q,a}^*[\epsilon_\chi^2 X_\chi |F|^2]\right|
 \ll_{A,\ell}q^{-1/4-\delta/2}(\log q)^{\ell}\norm f_1^2 .
\]
Insert this bound and the two preceding evaluations into
\eqref{eq:root-decomp}. Since $q^{-1/2}\le q^{-1/4}$, for a sufficiently
large choice of $C_{A,\ell}$ the numerator is
at least $T/2-\Delta$. When this is positive the mean of the
nonnegative weight is positive as well. Dividing by its upper bound
$2D_F$ proves \eqref{eq:root-filter}.
\end{proof}

\subsection{Proof of Theorem~\ref{thm:shift}}
For $D_F>0$, we have $\max_\chi |Y_\chi|\ge T/D_F$ since
$|Y_\chi|=|X_\chi|$. For the signed real part we use
Lemma~\ref{lem:root-filter}. Set $h=1/2$ for the modulus and
$h=1/4$ for the signed real part.

\smallskip
\noindent\textbf{Part 1.} Since $0<\beta(A)<1/2$, the range in the
chosen row is equivalent to $0<b<1$ and $\beta(A)b^2<h$. Choose
\[
 b<\rho<1,\qquad \beta(A)\rho^2<h,\qquad
 0<\xi<\min\{1-\rho^2,h-\beta(A)\rho^2\}.
\]
When $\beta(A)\le1/4$, every $b<\rho<1$ gives
$\beta(A)\rho^2<1/4$. Apply Lemma~\ref{lem:meso-short} with
$b\sqrt{\mathcal J(A)}$ in place of $b$. It gives
$HK\le q^{\rho^2+\xi}$ and $K\le q^{\beta(A)\rho^2+\xi}$.
Hence $2H<q$ for large $q$ and $D_F=\norm f_2^2=1$ by
\eqref{eq:oddorthshort}.
With $Z=\sqrt q$ and $\sigma_*=s_+$ the left side of
\eqref{eq:short-resonance} equals $\langle Bf,f\rangle$.
Lemma~\ref{lem:negative} gives
\[
 E_q(f)\ll \sqrt{KH\log(2H)/q}=o(1).
\]
Since $K=o(q^h)$, \eqref{eq:left-two-averages} gives
$T\gg_{A,\ell,b}(\log q)^\ell\exp(b\sqrt{\mathcal J(A)}\,\Psi(q))$.
For the real part, $h=1/4$ and
$q^{-1/4}\norm f_1^2\le q^{-1/4}K=o(1)$, so $\Delta=o(T)$
in Lemma~\ref{lem:root-filter}. The two estimates for the maxima,
followed by multiplication by $q^\delta$, prove \eqref{eq:shift-uniform}.

\smallskip
\noindent\textbf{Part 2.} Here the range of $b$ gives $b^2/2<h$.
For even characters take $\theta=(b^2/2+h)/2$.
For odd characters fix $\varepsilon>0$ and choose
\[
 b^2/2<\theta<\min\{h,(b^2+\varepsilon)/2\}.
\]
Since $b<\sqrt{2\theta}$, choose $0<\lambda<2\sqrt2\,e^{-A}$
with $\lambda\sqrt\theta/2>b e^{-A}$. Use the long resonator of
Section~\ref{sec:reflected-kernel} on $Q<q\le2Q$, keeping $f$ and
$\sigma_*$ fixed for odd characters. By \eqref{eq:dBT} and
\eqref{eq:left-gal-test},
\[
 K\le N(1+Z)=Q^{\theta+o(1)},\qquad
 \langle Bf,f\rangle\gg_{A,\theta,\lambda}
 \sqrt{\log_2 Q}\exp\!\left(\frac{\lambda}{2}\Phi(N)\right).
\]
For even characters, orthogonality on $G$ gives
$D_F=\norm f_2^2-2|F(\chi_0)|^2/(q-1)\asymp1$, since
$\norm f_1^2\le4K$. There is no negative congruence term.

For odd characters each $m$ in the support has prime factors below
$Q$ and $\log m\ll_{A,\theta,\lambda}(\log Q)^{6/5}$.
Lemma~\ref{lem:exceptional} gives $E_q(f)\le1$ and
$D_F=\norm f_2^2\asymp1$ outside $O_{A,\ell,b,\varepsilon}(K^2(\log Q)^{1/5})$
primes. This suffices since
\[
 K^2(\log Q)^{1/5}\le Q^{2\theta+o(1)}
 \le\keybound{Q^{b^2+\varepsilon}}
\]
for large $Q$ by the strict inequality $2\theta<b^2+\varepsilon$.

In both families \eqref{eq:left-two-averages} now yields
$T\gg_{A,\ell,\theta,\lambda}(\log q)^{\ell}\sqrt{\log_2Q}\exp(\lambda\Phi(N)/2)$.
For the real part we have $\theta<1/4$, so
$q^{-1/4}\norm f_1^2\le 4q^{-1/4}K=o(1)$.
It follows that $\Delta\ll_{A,\ell}(\log q)^\ell=o(T)$
in Lemma~\ref{lem:root-filter}.
Finally $\Phi(N)/\Phi(q)=\sqrt\theta+o(1)$ uniformly in $(Q,2Q]$.
The choice of $\lambda,\theta$ and the definition of $Y_\chi$ give
\eqref{eq:shift-density}.

\newpage
\subsection{The threshold for the signed real part}
\label{sec:threshold}
It remains to justify the range of shifts in part~1 of
Theorem~\ref{thm:shift}. As in Lemma~\ref{lem:meso-short},
$\beta(A)$ is the mean of $(u-1)/(2u-1)$ on $[1,\infty)$ with
density $e^{-2Au}/(\mathcal J(A)u(2u-1))$. In particular
$0<\beta(A)<1/2$. Increasing $A$ by $a>0$ reweights this
strictly increasing function by the strictly decreasing function
$e^{-2au}$. Their covariance is strictly negative, as is seen by
integrating the product of their differences at two independent
points. Thus $\beta$ is strictly decreasing. It is continuous by
dominated convergence, and direct integration gives
\[
 \mathcal J(0)=\log 2,\qquad
 \beta(0)=1-\frac{1}{2\log 2}>\frac14.
\]

We locate the crossing of $1/4$ by two rational bounds. For $t>0$ put
\[
 F(t)=\int_0^\infty\frac{e^{-v}}{v+t}\,\mathrm dv .
\]
With $v=2A(u-1)$ for $A>0$, partial fractions and integration by parts give
\[
 e^{2A}\mathcal J(A)=F(A)-F(2A),\qquad
 e^{2A}\int_1^\infty\frac{e^{-2Au}}{(2u-1)^2}\,\mathrm du
 =\frac{1-AF(A)}2 .
\]
Consequently
\[
 4e^{2A}\mathcal J(A)\left(\frac14-\beta(A)\right)
 =2-(3+2A)F(A)+3F(2A).
\]

We evaluate the right side at $A=0.04861$ and $A=0.04862$
using rational arithmetic. To approximate $F(t)$ for $0.04861\le t\le0.1$,
split the integral at $20$. The constant term in the Taylor expansion
of $e^{-v}$ contributes $\int_0^{20}(v+t)^{-1}\,\mathrm dv=\log(1+20/t)$
on the first interval. Put
\[
 P(z)=2\sum_{j=0}^{11}\frac{z^{2j+1}}{2j+1},\qquad
 R_0=8P(1/3)+P\left(\frac{20-255t}{20+257t}\right).
\]
For $|z|\le1/3$ the error in approximating
$\log((1+z)/(1-z))$ by $P(z)$ is at most
$2|z|^{25}/(25(1-z^2))$. Both arguments above satisfy this restriction.
Factoring $2^8$ out of $1+20/t$ therefore gives
$|R_0-\log(1+20/t)|<10^{-12}$. Compute
\[
 R_k=\frac{20^k}{k}-tR_{k-1}\quad(1\le k\le70),\qquad
 \widetilde F(t)=\sum_{k=0}^{70}\frac{(-1)^k R_k}{k!}.
\]
With the exact logarithm, $R_k$ would be
$\int_0^{20}v^k/(v+t)\,\mathrm dv$ by polynomial division.
The initial error propagates with factor $(-t)^k$. Taylor's
remainder for $e^{-v}$ after degree $70$ is at most $v^{71}/71!$
for $v\ge0$. Using $v^{71}/(v+t)\le v^{70}$ and bounding
$1/(v+t)$ by $1/20$ on the tail gives
\[
 |F(t)-\widetilde F(t)|
 \le e^t10^{-12}+\frac{20^{71}}{71\cdot71!}+\frac{e^{-20}}{20}
 <2\cdot10^{-10}.
\]
For the last inequality one may use $e^t\le10/9$ and $e>8/3$.
Direct substitution in the finite sums gives
\[
 \left\lfloor 10^9\big(2-(3+2A)\widetilde F(A)+3\widetilde F(2A)\big)
 \right\rfloor
 =\begin{cases}
 -8630 & A=0.04861,\\
 105   & A=0.04862 .
 \end{cases}
\]
Replacing $\widetilde F$ by $F$ changes the quantity inside the floor
by at most $10^9(6+2A)\cdot 2\cdot10^{-10}<2$ at either shift. Hence
\[
 \keybound{\beta(0.04861)>\tfrac14>\beta(0.04862)}.
\]
Continuity and strict monotonicity locate the unique crossing between
these two shifts. In particular, if $A\ge1/20$ then $\beta(A)<1/4$,
so both rows in part~1 admit every fixed $0<b<1$.

\newpage
\section{Pointwise comparison for an individual character}
\label{sec:pointwise}
Let $\chi$ be a primitive nonprincipal character of conductor $q$, with $a$ and $A_a(q)$ as in \eqref{eq:A}. Write
\[
 H(s)=\left(\frac q\pi\right)^{(s+a)/2}
       \Gamma\!\left(\frac{s+a}{2}\right),\qquad
 \Lambda(s,\chi)=H(s)L(s,\chi).
\]
The functional equation is $\Lambda(s,\chi)=\epsilon_\chi\Lambda(1-s,\bar\chi)$ with $|\epsilon_\chi|=1$ \cite[\S25.15(i)]{DLMF}.

\begin{proof}[Proof of Theorem~\ref{thm:pointwise}, part 1]
Abbreviate $L=L(1/2,\chi)$, $L'=L'(1/2,\chi)$ and $A=A_a(q)$. At the center the functional equation and its first derivative give
\[
 L=\epsilon_\chi\bar L,\qquad
 L'+\epsilon_\chi\overline{L'}=-2AL,
\]
because $H'(1/2)/H(1/2)=A$. Multiply the second equality by $\bar L$
and use $\epsilon_\chi\bar L=L$ to obtain \eqref{eq:projection}.
The modulus bound follows by $|\Re(L'\bar L)|\le |L'||L|$ for
$L\ne0$ and is trivial at a central zero. For real primitive $\chi$
the quadratic Gauss sum evaluation gives $\epsilon_\chi=1$.
Since $L,L'$ are real, the second equality gives $L'=-AL$.
\end{proof}

\begin{lemma}\label{lem:polys}
Let $F$ be a real entire function of order at most one with only real
zeros. For $A>0$ write $D_A=\mathrm d/\mathrm dt-iA$.
For $\Im z\ge0$ and all integers $0\le j\le\ell$,
\begin{equation}
 |D_A^jF(z)|\le A^{j-\ell}|D_A^\ell F(z)|.
 \label{eq:poly}
\end{equation}
\end{lemma}
\begin{proof}
First consider a nonzero polynomial $P$ with all zeros in the closed lower half-plane, counted with multiplicity. For $\Im z>0$,
\[
 \Im\frac{P'(z)}{P(z)}
 =-\sum_{P(\rho)=0}\frac{\Im z-\Im\rho}{|z-\rho|^2}\le0 .
\]
Thus $D_AP=P'-iAP$ has no zeros in the open upper half-plane.
For $\Im z\ge0$ away from zeros the same formula gives
$|P'(z)/P(z)-iA|\ge A$. At a zero the inequality
$|D_AP(z)|\ge A|P(z)|$ is automatic. Since $D_AP$ again has all its
zeros in the closed lower half-plane, iteration proves \eqref{eq:poly}
for these polynomials.

For completeness, a nonzero $F$ as in the statement has a genus-at-most-one Hadamard product
\[
 F(t)=C t^m e^{dt}\prod_{\rho\ne0}(1-t/\rho)e^{t/\rho},
 \qquad C,d\in\mathbb R .
\]
The constants are real by restriction to the real axis after removing
the zero at the origin. Each finite partial product has the form
$P(t)e^{d_1t}$ with $P$ real-rooted and $d_1$ real. For this product,
let $n\to\infty$ in $P(t)(1+d_1t/n)^n$. The approximants are real-rooted
and converge locally uniformly, as do their derivatives. Thus
\eqref{eq:poly} holds for each partial product. Passing to the limit
over the products proves it for $F$ throughout the closed upper half-plane.
\end{proof}

\begin{proof}[Proof of Theorem~\ref{thm:pointwise}, part 2]
Write $T=\log q$, $A=A_a(q)=T/2+O(1)$, and take $q$ so large
that $A\ge T/3$. Choose a square root of $\epsilon_\chi$ and set
\[
 F(t)=\epsilon_\chi^{-1/2}\frac{\Lambda(1/2+it,\chi)}{H(1/2)}.
\]
The completed function is entire of order one
\cite[Ch.~5]{IK}. The functional equation makes $F$ real on the real
axis. At each pole $s=-a-2n$ of $H$, the reflected value
$\Lambda(1-s,\bar\chi)$ is nonzero by the Euler product or, at
$1-s=1$, by Dirichlet's nonvanishing theorem
\cite[(25.15.9)]{DLMF}. Hence $\Lambda$ has no zeros at these
poles, and the hypothesis puts all zeros of $F$ on the real axis.
If $F(0)=0$, \eqref{eq:conditional} is immediate. Otherwise write
$S=\sum_\gamma 1/\gamma^2$, where $\gamma$ runs over the zeros of $F$
with multiplicity. The sum converges by the order of $F$.
Take the imaginary part of
the logarithmic derivative of its Hadamard product at $t=-3i/2$.
The exponential factors contribute only real constants, so
\[
 \frac T2+O(1)=\Re\frac{\Lambda'}{\Lambda}(2,\chi)
 =\Im\frac{F'}{F}(-3i/2)
 =\sum_\gamma\frac{3/2}{\gamma^2+9/4}\le\frac32 S.
\]
Here $L'/L(2,\chi)=O(1)$ uniformly by absolute convergence.
Thus $S\ge T/3-O(1)$. Since $(F'/F)'(0)=-S$, we have
$F'(0)^2-F(0)F''(0)=SF(0)^2$. Expanding the square gives
\[
 |D_A^2 F(0)|^2
 = (A^4+2A^2S)F(0)^2+2A^2F'(0)^2+F''(0)^2.
\]
Applying \eqref{eq:poly} with $j=2$ gives, for every $\ell\ge2$,
\begin{equation}
 |D_A^\ell F(0)|\ge A^\ell|F(0)|\sqrt{1+2S/A^2}
    \ge \keybound{\left(1+\frac{5}{4T}\right)}A^\ell|F(0)|
 \label{eq:second-gain}
\end{equation}
for all sufficiently large $q$. Indeed, substituting the lower bound
for $S$ gives a factor $1+4/(3T)+O(T^{-2})$.

It remains to control the gamma factor uniformly in $\ell$.
Remove its linear term by writing
\[
 h_a(t)=e^{iAt}\frac{H(1/2)}{H(1/2+it)},\qquad
 M=\max_{\substack{a\in\{0,1\}\\|t|=1}}|h_a(t)|.
\]
The powers of $q/\pi$ cancel by \eqref{eq:A}, so $M$ is absolute.
Both functions $h_a$ are entire, with $h_a(0)=1$ and $h_a'(0)=0$.
The exact identity
\[
 L(1/2+it,\chi)=\epsilon_\chi^{1/2} h_a(t)e^{-iAt}F(t)
\]
gives
\[
 i^\ell\epsilon_\chi^{-1/2}L^{(\ell)}(1/2,\chi)
 =D_A^\ell F(0)+\sum_{k=2}^\ell\binom{\ell}{k}
                 h_a^{(k)}(0)D_A^{\ell-k}F(0).
\]
Cauchy's estimate gives $|h_a^{(k)}(0)|\le M k!$.
For $\ell\le A/2$, \eqref{eq:poly} therefore bounds the sum in
absolute value by
\[
 M|D_A^\ell F(0)|\sum_{k=2}^\ell(\ell/A)^k
 \le 2M\frac{\ell^2}{A^2}|D_A^\ell F(0)|.
\]
Take $c_0=1/(12\sqrt M)$. For $2\le\ell\le c_0\sqrt T$ and large $q$,
we have $\ell\le A/2$ and $2M\ell^2/A^2\le1/(8T)$.
Now \eqref{eq:second-gain}, $|F(0)|=|L(1/2,\chi)|$ and
$(1-1/(8T))(1+5/(4T))\ge1+1/T$ give \eqref{eq:conditional}.
\end{proof}

\subsection*{An individual character to the left of the center}
Suppose all nontrivial zeros of $L(s,\chi)$ lie on the critical line,
and let $\sigma$ lie in a fixed compact interval $I\subset(0,1/2]$.
Use the logarithmic derivative
\[
 A_\sigma=\frac{H'(\sigma)}{H(\sigma)}
   =\frac12\left(\log\frac q\pi+\psi\left(\frac{\sigma+a}{2}\right)\right).
\]
For every fixed $\ell\ge1$ and sufficiently large $q$,
\begin{equation}
 |L^{(\ell)}(\sigma,\chi)|
 \ge (1-O_{I,\ell}((\log q)^{-2}))A_\sigma^{\ell} |L(\sigma,\chi)|.
 \label{eq:left-individual}
\end{equation}
To prove this, take $z=i(1/2-\sigma)$ so that $\Im z\ge0$ and
$1/2+iz=\sigma$. For the function $F$ above, set
$F_\sigma(t)=H(1/2)F(z+t)/H(\sigma)$. Then
\[
 L(\sigma+it,\chi)=\epsilon_\chi^{1/2}e^{-iA_\sigma t}
 \left(e^{iA_\sigma t}\frac{H(\sigma)}{H(\sigma+it)}\right)F_\sigma(t).
\]
The factor in parentheses equals one and has first derivative zero
at the origin. As before, the powers of $q/\pi$ cancel, so its
derivatives at zero of each fixed order are uniformly bounded for $\sigma\in I$.
Since $A_\sigma=\tfrac12\log q+O_I(1)>0$ for large $q$,
\eqref{eq:poly} at $z$ gives
$|D_{A_\sigma}^j F_\sigma(0)|\le
 A_\sigma^{j-\ell}|D_{A_\sigma}^\ell F_\sigma(0)|$ for $j\le\ell$.
Leibniz's rule bounds all terms differentiating the parenthesized
factor by $O_{I,\ell}(A_\sigma^{-2}|D_{A_\sigma}^\ell F_\sigma(0)|)$
in total. The case $j=0$ and $|F_\sigma(0)|=|L(\sigma,\chi)|$ give
\eqref{eq:left-individual}. For fixed $A>0$ one can take $I=[1/4,1/2]$
and $\sigma=1/2-A/\log_2 q$ once $q$ is sufficiently large.

\newpage
\section{An upper bound in the conductor aspect}
Throughout this section $q$ is an odd prime and $\chi$ is a
nonprincipal character modulo $q$. For fixed $\ell\ge0$ and every
$\varepsilon>0$ we have
\begin{equation}
 \max_{\substack{\chi\bmod q\\\chi\ne\chi_0}}
 |L^{(\ell)}(1/2,\chi)|\ll_{\ell,\varepsilon}\keybound{q^{1/6+\varepsilon}}
 \qquad(q\ \mathrm{prime}).
 \label{eq:upper}
\end{equation}
It suffices to take $0<\varepsilon<1$. For cube-free conductor $q$,
Petrow and Young \cite[Corollary~1.3]{PY} give
$L(1/2+it,\chi)\ll_\varepsilon(q(1+|t|))^{1/6+\varepsilon/2}$.
The function $(1+s)^{-2}L(s,\chi)$ is holomorphic in
$1/2\le\Re s\le2$ and has finite order there. On the left edge the
bound above applies, and on the right edge use absolute convergence.
Phragmén--Lindelöf therefore gives
$L(s,\chi)\ll_\varepsilon q^{1/6+\varepsilon/2}$ in the strip for
$|\Im s|\le1$. For $\Re s<1/2$ in either disc below, apply the
functional equation at $1-s$ with the conjugate character.
For large $q$ the gamma quotient is bounded on both discs, and
\[
 \left|\frac{H(1-s)}{H(s)}\right|\ll q^{1/2-\Re s}
 \ll\begin{cases}
  1 & (|s-1/2|\le1/\log q),\\
  q^{A/\log_2q} & (|s-s_-|\le1/\log q).
 \end{cases}
\]
Cauchy's estimate on the first circle gives \eqref{eq:upper} since
$\ell!(\log q)^\ell\ll_{\ell,\varepsilon}q^{\varepsilon/2}$.
On the second circle it gives, for fixed $A>0$,
\[
 q^{-A/\log_2q}\max_{\chi\bmod q,\ \chi\ne\chi_0}
 |L^{(\ell)}(s_-,\chi)|\ll_{A,\ell,\varepsilon}q^{1/6+\varepsilon}.
\]

\end{document}